\documentclass[12pt,reqno]{amsart}
\usepackage{amsmath}
\usepackage{amssymb}
\usepackage{amsthm}
\usepackage{tikz-cd}
\usepackage{hyperref}

\newtheorem{term}{Terminology}[section]

\newtheorem{remark}[term]{Remark}

\theoremstyle{definition}
\newtheorem{definition}[term]{Definition}

\theoremstyle{plain}
\newtheorem{theorem}[term]{Theorem}
\newtheorem{proposition}[term]{Proposition}
\newtheorem{cor}[term]{Corollary}
\newtheorem{lemma}[term]{Lemma}
\newtheorem{convention}[term]{Convention}

\DeclareMathOperator{\spec}{\text{Spec}}

\DeclareMathOperator{\aut}{\text{Aut}}
\DeclareMathOperator{\Hom}{\text{Hom}}

\DeclareMathOperator{\Gal}{\text{Gal}}

\newcommand{\FGS}{FGS}

\begin{document}
\title{Analogue of Nori fundamental group scheme over perfect fields}
 \author{
   Manish Kumar
  }  \address{
Statistics and Mathematics Unit\\
Indian Statistical Institute, \\
Bangalore, India-560059
  }
\email{manish@isibang.ac.in}
 \author{
   Raushan Toor Nair
  }  \address{
Statistics and Mathematics Unit\\
Indian Statistical Institute, \\
Bangalore, India-560059
  }
\email{rs\_math2103@isibang.ac.in}

\begin{abstract}
  We define an analogue of Nori fundamental group-scheme  of a geometrically connected variety over a perfect field 
  and show that it admits a fundamental exact sequence similar to that of the \'etale fundamental group.
  We also define tame analogues of the fundamental group-scheme and deduce a fundamental exact sequence
  for the tame fundamental group-schemes. 
  As a consequence we also obtain a Lefschetz type theorem for these fundamental group-schemes.
\end{abstract}

\maketitle
\section{Introduction}
Let $k$ be a field. 
Nori defined a fundamental group-scheme \cite{Nori1982} for a connected $k$-scheme $X$ with a rational base point $x$.
He defines a category $\mathcal C$, whose objects are triples $(G,P,p)$, where $G$ is a finite $k$-group-scheme, 
$P$ is a principal $G$-bundle over $X$ and $p$ is a rational point of $P$ lying over $x$, such that a morphism between 
$(G,P,p)$ and $(H,Q,q)$ consists of a group-scheme homomorphism $\phi$ from $G$ to $H$, 
a morphism from $P$ and $Q$ which sends $p$ to $q$ and intertwines the action of $G$ and $H$. 
We have a forgetful functor $F$ from the category $\mathcal C$ to the category of Affine $k$-group-schemes, mapping 
$(G,P,p)$ to $G$.
He defines the fundamental group-scheme $\pi(X,x)$, as the limit of the functor $F$. 
He also shows that $\pi^N(X,x) \times_k {\bar k} \cong \pi^N(X_{\bar k},x_{\bar k})$ where $\bar k$ is the separable closure of $k$ and $\pi^N(\spec k)$ is trivial.
So we cannot have an analogue of the fundamental exact sequence of \'etale fundamental groups
$$1\longrightarrow \pi_1^{et}(X_{\bar k},\bar x) \longrightarrow \pi_1^{et}(X,\bar x) \longrightarrow G_k \longrightarrow 1$$
in the Nori setup with this definition. Here $\bar x$ is a geometric point of $X$ and $G_k$ is the absolute Galois group of $k$.

In \cite{zhangNorisFundamentalGroup2018}, Zhang extends Nori's definition to a $k$-scheme $X$ with an arbitrary (not necessarily rational) base
point $x:T \longrightarrow X$, where the category of triples consists of objects $(G,P,p)$, where $p$ is a $T$-point of 
$P$ lying over $x$, and morphisms are defined similarly as above. 
We similarly have a forgetful functor and its limit is denoted by $\pi^N(X/k,x)$.
He shows that when $x:\spec \mathbb C \longrightarrow \spec \mathbb R$ is taken to be the geometric base point, 
$\pi^N(\spec \mathbb R/\mathbb R,x)$ is an infinite group-scheme over $\mathbb R$.

Zhang further investigates the natural analogues of the fundamental exact sequence 
\cite[Proposition 5.2]{zhangNorisFundamentalGroup2018} and \cite[Theorem 6.1]{zhangNorisFundamentalGroup2018},
and shows that in general they are not short exact sequences.

We extend the construction of Nori and Zhang for connected scheme over perfect fields to define a new 
fundamental group-scheme $\pi^I(X/k,x)$ which satisfy an analogue of the
fundamental short-exact sequence (Theorem \ref{shortexactsequence}), namely
\begin{theorem} 
  Let $k$ be a perfect field with a fixed algebraic closure $\bar k$,
  and let $X$ be a geometrically connected variety over $k$ with a geometric point $\bar x$. 
  Then the sequence
  $$0 \longrightarrow \pi^N(X_{\bar k},\bar x) \longrightarrow \pi^I(X/k,\bar x)\times \bar k \longrightarrow 
  \pi^I(k/k)\times \bar k \longrightarrow 0 $$
  is exact. Here $\pi^I(k/k)$ is the constant group-scheme over $k$ associated to the absloute Galois group $\Gal(\bar k/k)$.
\end{theorem}

We also define tame analogue of these group-schemes, which 
extend the notions of tame fundamental group-schemes defined in \cite{BISWAS2025315} over algebraically closed fields to perfect fields.
We also see that our tame fundamental group-schemes satisfy an analogue of the
fundamental exact sequence in Theorem \ref{tameshortexactsequence}, namely:
\begin{theorem}
  Let $X$ be a geometrically connected smooth projective variety over a perfect field $k$.
  Let $D$ be a reduced divisor on $X$.
  Let $x:\spec \bar k \longrightarrow X$ be a geometric point with its image lying outside $D$.
  Then the sequence 
  $$ 
  0 \longrightarrow \pi^{nt}(X_{\bar k}/\bar k,D_{\bar k},x) \longrightarrow 
  \pi^{nt}(X/k,D,x)\times \bar k \longrightarrow \pi^{nt}(k/k) \times \bar k\longrightarrow 0
  $$
  is exact.
\end{theorem}

We use these short exact sequences to deduce a Lefschetz type theorem
(Theorem \ref{LefschetzExtended}) for the fundamental group-scheme.
\begin{theorem}
  Let $X$ be a geometrically connected smooth 
  projective variety over a perfect field $k$, and $L$ be an ample line 
  bundle over $X$. 
  Let $\bar k$ be a fixed algebraic closure of $k$.
  \begin{enumerate}
    \item 
      Assume that $\dim X \geq 2$. Then there is an integer $d_1(X,L)$ such that for any smooth divisor 
      $D \in |L^{\otimes d}|$, where $d > d_1(X,L)$, the natural homomorphism between the fundamental group-schemes
      $$\rho: \pi^I(D/k,x) \longrightarrow \pi^I(X/k,x)$$
      is surjective (faithfully flat), where $x$ is a geometric point of $D$. 
    \item 
      Assume that $\dim X\geq 3$. There is an integer $d_2(X,L)$ such that for any smooth divisor
      $D \in |L^ {\otimes d}|$ where $d > d_2(X,L)$, the homomorphism $\rho$ is an isomorphism. 
  \end{enumerate}
\end{theorem}

We have a similar Lefschetz type theorem for the tame analogue (see Theorem \ref{tameLefschetz}).

Section 2 contains various preliminary results we use to deduce the above results about the
fundamental group-scheme $\pi^I(X/k,x)$.
Section 3 contains the definition of the fundamental group-scheme $\pi^I(X/k,X)$, whose properties we explore in 
section 4. 
In section 5, we recall various notions of tameness, using which we define our analogues of the 
tame fundamental group-scheme. 
In section 6, we deduce Lefschetz type theorems.

\subsection*{Acknowledgements}
The first author of the paper is partially supported by a SERB Core grant (CRG/2023/006248).
\section{Preliminary Definitions and Results}

Let $k$ be a field. By a variety over $k$, we mean a separated finite type integral scheme over $k$.
Let $G$ be a finite group-scheme over $k$. 
We say that $G$ is a constant group-scheme if $G$ is isomorphic as a scheme to a disjoint union of $\spec k$.

\subsection{Diagram results for Groups and Group Schemes}
This section contains some diagram results in the category of affine $k$-group-schemes.

We have following analogue of five lemma for group-schemes.
\begin{lemma}\label{fiveLemma}
  Let 
  $$
  \begin{tikzcd}
    0 \arrow[r] & A \arrow[r,"i"]\arrow[d,"f"] & B \arrow[r,"q"]\arrow[d,"g"] & C \arrow[r]\arrow[d,"h"] & 0 \\
    0 \arrow[r,] & A' \arrow[r,"i'"] & B' \arrow[r,"q'"] & C' \arrow[r] & 0
  \end{tikzcd}
  $$
  be a commutative diagram of affine group-schemes over $k$, such that the rows are short exact sequences.
  If two of the three vertical maps are faithfully flat, then so is the third.
\end{lemma}

\begin{proof}
  Suppose first that $f$ and $g$ are faithfully flat. 
  Since the diagram commutes, we have $h \circ q = q' \circ g$.
  Since $q'$ is faithfully flat (being a quotient map) and $g$ is faithfully flat by hypothesis, 
  the composition $q' \circ g$ is faithfully flat. 
  Hence $h \circ q$ is faithfully flat. 
  As $q$ is faithfully flat, it follows that $h$ is faithfully flat.

  Next, suppose that $g$ and $h$ are faithfully flat. 
  Taking kernels (equivalently, taking the fiber product with the identity section of the group-schemes) 
  shows that $f$ is faithfully flat.

  Finally, suppose that $f$ and $h$ are faithfully flat. 
  We show that $g$ is faithfully flat.
  Since $B'$ is an $A'$-torsor over $C'$, the fiber product $B'' = B' \times _{q',h} C$ is an $A'$-torsor over $C$ and 
  the map $g$ induces a map $g':B\longrightarrow B''$. 
  Note that $B''$ is again a $k$-group-scheme. 
  Since $h$ is faithfully flat, 
  the morphism $g$ is faithfully flat if and only if the morphism $g'$ is faithfully flat. 
  Since $f$ is faithfully flat, to show that $g'$ is flat, it 
  is enough to show that $g'$ is a map of torsors over $C$, i.e., the following diagram commutes
  \begin{center}
    \begin{tikzcd}
      A \times B \arrow [rrrr,"m_B\circ (i \times Id _ B)"]\arrow[d,"f \times g'"]       &&&& B\arrow[d,"g'"]\\
      A' \times B'' \arrow [rrrr,"m_{B''} \circ (i'' \times Id_{B''})"]                  &&&& B''
    \end{tikzcd}
  \end{center}
  where $i''$  the pullback of $i'$ along the trivial map from $A'$ to $C$.
  Consider the diagram 
  $$ 
  \begin{tikzcd}
    A \arrow[r,"i"]\arrow[d,"f"] & B\arrow[r,"q"]\arrow[d,"g'"] & C\arrow[d,"Id_C"] \\
    A'\arrow[r,"i''"]\arrow[d,"Id_{A'}"] & B''\arrow[r]\arrow[d] & C\arrow[d,"h"] \\
    A'\arrow[r,"i'"] & B'\arrow[r,"q'"] & C' 
  \end{tikzcd}
  $$
  We claim that $g' \circ i = i '' \circ f$. Indeed,
  \begin{align*}
    g' \circ i
      &= g \circ i \times q \circ i \\
      &= i' \circ f \times 1_{A,C} \\
      &= i' \circ f \times 1_{A',C}\circ f \\
      &= i '' \circ f 
  \end{align*}
  where $1_{A,C}$ and $1_{A',C}$ denote the trivial morphism from $A$ to $C$ and $A'$ to $C$ respectively.

  It therefore remains to verify that 
  $m_{B''} \circ (i'' \times Id_{B''}) \circ (f \times g') = g' \circ m_B \circ (i \times Id_B)$.

  \begin{align*}
     g' \circ m_B \circ (i \times Id_B) &= m_{B''} \circ (g' \times g') \circ (i \times Id_B)\\
        &= m_{B''} \circ ((g'\circ i) \times g') \\
        &= m_{B''} \circ ((i''\circ f) \times g') \\
        &= m_{B''} \circ (i'' \times Id_{B''}) \circ (f \times g')
  \end{align*}

  Hence $g'$ if faithfully flat, and therefore $g$ is faithfully flat as well.
\end{proof}

  Given a finite group-scheme $G$ over a field $k$, 
  we denote the connected component containing the identity of $G$ by $G^0$.
  We see that $G^0$ is a normal subgroup-scheme of $G$, and it's quotient $G/G^0$ is \'etale. 
  We call this the \'etale quotient of $G$ and denote it
  by $G^{et}$. This gives us the sequence 
  $$ 1 \longrightarrow G^0 \longrightarrow G \longrightarrow G^{et} \longrightarrow 1$$ 
  where $1$ denotes the trivial group-scheme. When $k$ is perfect, the sequence splits, and 
  $G \cong G^0 \rtimes G^{et}$ (see \cite[3.7 I]{Tate1997FiniteFlat} and \cite[3.7 IV]{Tate1997FiniteFlat}).

\begin{theorem}\label{etaleQuotientIsConstant}
  Let $G_1,G_2$ and $H$ be finite group-schemes over a field $k$ and suppose their \'etale quotients $G_1^{et}, G_2^{et}$ and $H^{et}$ are
  constant group-schemes. Suppose that we have $\phi_1 :G_1 \longrightarrow H$ and $\phi_2:G_2 \longrightarrow H$ homomorphisms
  of group-schemes, then the \'etale quotient of the fiber product $G=G_1 \times _H G_2$ is also constant group-scheme.
\end{theorem}

\begin{proof}
  We first show that $G_1^0 \times_H G_2^0$ is connected. 
  Since both $G_1^0$ and $G_2^0$ are geometrically connected, 
  we have that $G_1^0 \times _k G_2^0$ is connected 
  (\cite[\href{https://stacks.math.columbia.edu/tag/04KV}{Tag 04KV}]{stacks-project}).
  Since $G_1^0 \times_H G_2^0$ is a closed subscheme of $G_1^0 \times _k G_2^0$ (whose underlying topological space is
  a point), we see that $G_1^0 \times_H G_2^0$ is connected. 
  Since $G_1^0 \times_H G_2^0$ is both open and closed inside $G$, we deduce that $G_1^0 \times_H G_2^0 = G^0$ 

  We now show that $G/G^0$ is isomorphic to $G_1 ^{et} \times _{H^{et}} G_2^{et}$, which gives the desired result. 
  For every $k$-scheme $T$, we have a short exact sequence
  \begin{equation}\label{eq:fiberproduct}
   0 \longrightarrow G^0(T) \longrightarrow G(T) \longrightarrow Z(T) \longrightarrow 0
  \end{equation}
  where $Z$ is a contravariant group-valued functor on the category of $k$-schemes, which assigns to a $k$-scheme $T$
  the group 
  $$G_1(T)/G_1^0(T) \times_{H(T)/H^0(T)} G_2(T)/G_2^0(T),$$
  the map $G^0(T) \longrightarrow G(T)$ is induced by the inclusion map and the map $G \longrightarrow Z$ is given by
  the map $(x,y) \mapsto (\bar x, \bar y)$ for every $k$-scheme $T$ and $(x,y) \in G(T)$. The fppf 
  sheafification of the short exact sequence \eqref{eq:fiberproduct} gives us the short exact sequence
  $$0 \longrightarrow G^0 \longrightarrow G \longrightarrow G_1 ^{et} \times _{H^{et}} G_2^{et} \longrightarrow 0,$$
  of finite group-schemes.
\end{proof}

\subsection{Equivariant Torsors and Descent}
We follow the treatment in \cite{mumford1994git}

\begin{definition}\label{equivariantSheaf}
  Let $k$ be a field, let $X$ be a $k$-variety, and let $\Gamma$ be a finite group acting on $X$.
  Let $G$ denote the finite constant $k$-group-scheme associated with $\Gamma$. 
  Denote by $m_G$ the multiplication morphism on $G$ and by $a:G \times X \longrightarrow X$ the action of $G$ on $X$. 
  A $\Gamma$-equivariant sheaf on $X$ consists of a sheaf $\mathcal F$ on $X$ together with an isomorphism 
  $\phi: a^* \mathcal F \longrightarrow p_2^* \mathcal F$, where $p_2$ denotes the projection of $G\times X$ to $X$,
  satisfying 
  $$ 
  p_{23}^* \phi \circ (Id_{G} \times a)^* \phi = (m_G \times Id_X)^*\phi
  $$
  where $p_{23}:G \times G \times X \longrightarrow G \times X$ denotes the projection onto the second and the third 
  factors.

  Let $\mathcal F_1$ and $\mathcal F_2$ be $\Gamma$-equivariant sheaves.
  A morphism $f:\mathcal F_1 \longrightarrow \mathcal F_2$ of $\Gamma$-equivariant sheaves is a morphism of sheaves $f$
  such that the following diagram commutes:
  $$
  \begin{tikzcd}
    a^* \mathcal F_1 \arrow[r,"a^*f"]\arrow[d] & a^*  \mathcal F_2\arrow[d]\\
    p_2^*  \mathcal F_1\arrow[r,"p_2^*f"] & p_2^*  \mathcal F_2.
  \end{tikzcd}
  $$
\end{definition}

\begin{remark} \label{tensorOfEquivariantSheafs}
  Suppose that $\mathcal F_1$ and $\mathcal F_2$ are $\Gamma$-equivariant sheaves with equivariant structures
  $\phi_i:a^* \mathcal F_i \longrightarrow p_2^* \mathcal F_i$ for $i=1,2$. 
  Then the tensor product $\mathcal F_1 \otimes_{\mathcal O_X} \mathcal F_2$ 
  carries a canonical $\Gamma$-equivariant structure, given by 
  $$ 
  \begin{aligned}
    a^* (\mathcal F_1 \otimes_{\mathcal O_X} \mathcal F_2) 
    & \xrightarrow {\sim} a^* \mathcal F_1 \otimes _{\mathcal O_{G \times X}} a^*  \mathcal F_2\\
    & \xrightarrow {\phi_1 \otimes \phi_2} p_2 ^*\mathcal F_1 \otimes _{\mathcal O_{G\times X}}p_2 ^*\mathcal F_2\\
    & \xrightarrow {\sim} p_2^* (\mathcal F_1 \otimes_{\mathcal O_X} \mathcal F_2).
  \end{aligned}
  $$
  The map above satisfies the cocycle condition and hence defines a $\Gamma$-equivariant structure 
  on the tensor product $\mathcal F_1 \otimes \mathcal F_2$.
\end{remark}

\begin{definition}
  Let $\mathcal F$ be a sheaf of $\mathcal O_X$-algebras on $X$.
  We say that $\mathcal F$ is a $\Gamma$-equivariant sheaf of $\mathcal O_X$-algebras if 
  $\mathcal F$ is a $\Gamma$-equivariant sheaf and 
  the unit, multiplication, and the distributive maps 
  are $\Gamma$-equivariant morphisms (see Remark \ref{tensorOfEquivariantSheafs}).
\end{definition}

\begin{definition}
  Let $\Gamma$ be a finite group and let $G$ be the constant finite $k$-group-scheme associated to $\Gamma$.
  Let $a: G \times X \longrightarrow X$ be the action of $G$ on $X$.
  Let $f:Y \longrightarrow X$ be an affine scheme over $X$. 
  Then we say that $Y$ is $\Gamma$-equivariant over $X$ if $f_*\mathcal O_Y$ is a $\Gamma$-equivariant sheaf of 
  $\mathcal O_X$-algebras over $X$. 
  Let $H$ be an affine group-scheme over $k$, and let $Q$ be an $H$-torsor over $X$. 
  We say that $Q$ is a $\Gamma$-equivariant $H$-torsor, if $Q$ is $\Gamma$-equivariant over $X$ and the action morphism
  $H \times Q \longrightarrow Q$ is also $\Gamma$-equivariant, where $H$ is equipped with the trivial action of $G$.
\end{definition}



\begin{theorem}
  Let $k$ be a field with algebraic closure $\bar k$ and let $X$ be a variety over $k$.
  Let $f:Y \longrightarrow X$ be a $\Gamma$-Galois \'etale cover of $X$.
  Let $x \in X(\bar k)$ be a geometric point of $X$ and let $y\in Y(\bar k)$ be a geometric point of $Y$ over $x$.
  Let $G$ be a finite group-scheme over $k$, and let $Q$ be a $G$-torsor over $Y$. 
  Suppose $Q$ is a $\Gamma$-equivariant torsor over $Y$ with a geometric point $q\in Q(\bar k)$ lying over $y$. 
  Then there exists a unique (up to isomorphism)
  $G$-torsor $P$ over $X$ with $p \in P(\bar k)$, such that the pullback of $P$ to $Y$ is the $G$-torsor $Q$ 
  and $q$ maps to $p$.
\end{theorem}

\begin{proof}
  By \cite[6.2, Example B]{Bosch1990NeronModels}, there exists a sheaf $\mathcal F$ on $X$ whose pullback to $Y$ is
  $f_*\mathcal O_Q$. 
  Since the equivalence of categories is compatible with tensor products, the multiplication morphism 
  descends, giving $\mathcal F$ the structure of a sheaf of $\mathcal O_X$-algebras.
  Let $P\longrightarrow X$ be the relative spectrum of $\mathcal F$ over $X$.
  A similar argument gives $P$ a $G$-torsor structure over $X$. 
  Moreover, we obtain a $p \in P(\bar k)$ 
  whose pullback is $q$ by observing $Q(\bar k) \cong P(\bar k) \times_{X(\bar k)} Y(\bar k)$ and 
  setting $p$ to be the composition of $q$ with the projection map $Q \longrightarrow P$.
\end{proof}

\subsection{Tower of Torsors}

We recall the results from \cite{Garuti2009}. 
For the rest of the section all schemes are assumed to be locally Noetherian., 
Let $B$ be a fixed base scheme.
Let $V$ be a finite, locally free $B$-scheme and $W$ an affine $B$-scheme of finite presentation. 
Then the functor $U \mapsto \Hom(V \times_B U,W \times_B U)$ on $B$-schemes is representable by a $B$-scheme of 
finite presentation $\underline{\Hom}_B(V,W)$.

\begin{theorem}(\cite[Theorem 1]{Garuti2009}\label{towerOfTorsors}
  Let $S$ be a $B$-scheme of finite presentation, $G$ a finite, locally free
  $B$-group-scheme and $H$ an affine $B$-group-scheme of finite presentation. 
  Let $X$ be a $G$-torsor over $S$ and $Y$ an $H$-torsor over $X$. 
  There exists a scheme $Z$ and an affine $B$-group-scheme of finite presentation $\Phi(G,H)$ such that:
  \begin{enumerate}
    \item 
      $G$ acts on $\Phi(G,H)$ and $H$ is a quotient of $\Phi(G,H)$;
    \item 
      $Z$ is a $\Phi(G,H)$-torsor over $X$ dominating $Y$ (in fact a trivial torsor over Y);
    \item 
      $Z$ is a $\Phi(G, H) \rtimes G$-torsor over $S$ dominating $X$.
  \end{enumerate}
\end{theorem}
\begin{remark}
  In the proof of the above theorem, $\Phi(G,H)$ is taken to be the scheme $\underline{\Hom}_B(G,H)$, the scheme representing all 
  $B$-scheme morphism from $G$ to $H$, and the group-scheme structure is given by the product structure on $H$.
  Let $G_\mu$ denote the group-scheme $G \times_B X$, viewed as an $X$-group-scheme via the map 
  $\mu:G \times_B X \longrightarrow X$ corresponding to the group action.
  The scheme $Z$ is taken to be the scheme $\underline{\Hom}_X(G_\mu,Y)$
\end{remark}

In the above, $\Phi(G,H)$ need not be a finite group-scheme in general, even when $H$ is a finite group-scheme.
But when $H$ is finite and $G$ is \'etale then $\Phi(G,H)$ is finite group scheme over $B$ (\cite[Lemma 1]{Garuti2009}).

\begin{theorem}\label{constantEtaleTowerOfTorsor}
  Let $B$ be the spectrum of a perfect field $k$. 
  Under the assumptions of Theorem \ref{towerOfTorsors}, suppose $G$ is a constant group-scheme and 
  $H$ is a finite group-scheme over $k$ such that the \'etale quotient $H^{et} = H/H^0$ is a constant group-scheme.
  Then the group-scheme $\Phi(G,H)$ defined in \ref{towerOfTorsors} is finite with constant \'etale quotient.
\end{theorem}

\begin{proof}
  We have that as a scheme $G$ is a finite disjoint union of $\spec k$, i.e. $G \cong \coprod \spec k$. 
  Thus 
  $$
  \begin{aligned}
    \underline{\Hom}(G,H) &\cong \underline{\Hom}(\coprod \spec k,H) \\
                          &\cong \prod \underline{\Hom}(\spec k,H) \\
                          &\cong \prod H 
  \end{aligned}
  $$
  Thus we get that $\Phi(G,H)$, as defined in Theorem \ref{towerOfTorsors} is a finite group-scheme with constant 
  \'etale quotient.
\end{proof}

\section{The Definitions}
  Let $X$ be a variety over a perfect field $k$, and let $x$ be a geometric point of $X$. 
  We first recall the construction of the fundamental group-scheme as in \cite{zhangNorisFundamentalGroup2018}.

  Consider the category $N(X/k,x)$ whose objects are triples $(G,P,p)$, where $G$ is a finite $k$-group-scheme, 
  $P$ is a $G$-torsor over $X$, and $p\in P(\bar k)$ lies over $x$. 
  A morphism between two such triples $(G_i,P_i,p_i)$, $i = 1,2$, is a pair of morphisms $(s,t)$, 
  where $s:G_1 \longrightarrow G_2$ is a homomorphism of group-schemes over $k$, 
  and $t:P_1\longrightarrow P_2$ is a morphism that intertwines the actions of the group-schemes and sends $p_1$ to $p_2$.
  This category comes equipped with a forgetful functor $F$ to the category of group-schemes, i.e., the functor sending
  $(G,P,p)$ to $G$ and a morphism $(s,t)$ to $s$. 
  The limit of the functor $F$ exists since the category is cofiltered (by 
  \cite[Proposition 3.4]{zhangNorisFundamentalGroup2018} and \cite[Remark 3.5(i)]{zhangNorisFundamentalGroup2018}).
  The fundamental group-scheme $\pi^N(X/k,x)$ is defined to be the limit of this functor
  in the category of group-schemes. 

\begin{definition}\label{theCategoryI}
  We define $I(X/k,x)$ as the full subcategory of $N(X/k,x)$ consisting
  of triples $(G,P,p)$ such that the \'etale quotient $G^{et}:=G/G^0$ of $G$ is a constant group-scheme.
\end{definition}

\begin{theorem}\label{catIAdmitsFiberProducts}
  The category $I(X/k,x)$ admits fiber products.
\end{theorem}

\begin{proof}
  Let $(G_1,P_1,p_1), (G_2,P_2,p_2)$, and $(H,Q,q)$ be objects of $I(X/k,x)$. 
  Consider morphisms $(s_i,t_i)$  from $(G_i,P_i,p_i)$ to $(H,Q,q)$ for $i=1,2$. 
  We know that the fiber product exists in $N(X/k,x)$ and is isomorphic to 
  $(G_1\times_H G_2, P_1\times_Q P_2, p_1 \times_q p_2)$. 
  To show that fiber products exist in $I(X/k,x)$, it is enough to show that, for $G = G_1\times _H G_2$,
  the group-scheme $G/G^0$ is constant.
  This follows from Theorem \ref{etaleQuotientIsConstant}.
\end{proof}

\begin{theorem}\label{catIIsCoFiltered}
  The category $I(X/k,x)$ is cofiltered.
\end{theorem}

\begin{proof}
  By Theorem \ref{catIAdmitsFiberProducts}, the category admits fiber products. 
  The object $(\spec k, X, x)$ is the final object of the category.
  Therefore, by \cite[\href{https://stacks.math.columbia.edu/tag/002O}{Lemma 002O}]{stacks-project}, we conclude 
  that the category is cofiltered.
\end{proof}

\begin{definition}\label{theFundamentalGroupSchemeDefinition}
  Let $F$ denote the forgetful functor from the category
  $I(X/k,\bar x)$ to the category of finite group-schemes over $k$, sending $(G,P,p)$ to $G$.
  By Theorem \ref{catIIsCoFiltered}, $I(X/k,\bar x)$ is cofiltered.
  Thus, the limit of the forgetful functor $F$ from $I(X/k,\bar x)$ to the category of finite group-schemes
  exists. We define this limit as our new fundamental group-scheme of $X$ and denote the it by $\pi^I(X/k,\bar x)$. 
\end{definition}

  
We recall the existence of universal covers from \cite{zhangNorisFundamentalGroup2018}.

\begin{theorem}\label{universalCover}
  Let $J(X/k,x) \subset N(X/k,x)$ be a cofiltered full subcategory. 
  Then there exists a triple $(\pi^J(X/k,x),\tilde X_x,\tilde x)$ where $\tilde X_x$ is a $\pi^J(X/k,x)$-torsor over 
  $X$, $\tilde x: \spec \bar k \longrightarrow \tilde X_x$ is an geometric point of $\tilde X_x$ lying over $x$, 
  which satisfies the property that for any $(G,P,p)$ in $J(X/k,x)$ there exists a unique morphism 
  $$(\phi,h):(\pi^J(X/k,x),\tilde X_x,\tilde x) \longrightarrow (G,P,p) $$ 
  where $\phi:\pi^J(X/k,x) \longrightarrow G$ is a homomorphism of $k$-group-schemes and $h:\tilde X_x \longrightarrow P$ 
  is a morphism of $X$-schemes which sends $\tilde x$ to $p$ and intertwines the group actions.
\end{theorem}

\begin{proof}
  Proposition 4.1 from \cite{zhangNorisFundamentalGroup2018}.
\end{proof}

\begin{cor}\label{unviersalPropertyOfFundamentalGroupScheme}
  Let $\Hom_{grp.sch}(\pi^J(X/k,x),-)$ be the category whose objects are morphisms 
  $$\pi^J(X/k,x) \longrightarrow G$$ 
  where $G$ is a finite $k$-group-scheme, 
  and a morphism from the object $\pi^J(X/k,x)\longrightarrow G$
  to the object $\pi^J(X/k,x)\longrightarrow H$ is a 
  commutative diagram of $k$-group-scheme homomorphisms 
  $$ 
  \begin{tikzcd}
    & \pi^J(X/k,x) \arrow[ld] \arrow[rd]\\
    G \arrow[rr]& & H.
  \end{tikzcd}
  $$
  Then there is an equivalence of categories 
  $$
  \Hom_{grp.sch}(\pi^J(X/k,x),-) \xrightarrow \cong J(X/k,x).
  $$
\end{cor}

\begin{proof}
  Corollary 4.2 from \cite{zhangNorisFundamentalGroup2018}.
\end{proof}

\begin{proposition}
 Let $F$ be the functor from $I(X/k,\bar x)$ to the category $\FGS_{\bar k}$ of finite group-schemes over $\bar k$ sending $(G,P,p)$ to $G_{\bar k}$. Then the limit of $F$ is $\pi^I(X/k,\bar x)\times_k \bar k$.
\end{proposition}

\begin{proof}
 This is because inverse limits commute with fiber products. 
\end{proof}

\section{Properties of $\pi^I(X/k,x)$}

  As in the previous section, let $X$ be a variety over a perfect field $k$, let $\bar k$ be an algebraic closure of $k$ and let $x:\spec(\bar k)\longrightarrow X$ be a geometric point. We first show that changing the base point preserves the isomorphism class of the new fundamental group-scheme.

\begin{theorem}\label{basepointchange}
  Let $X$ be a variety over $k$. Let  $x_1,x_2: \spec \bar k \longrightarrow X$ be two geometric points of $X$. Then we have an isomorphism 
  $\pi^I(X/k,x_1) \cong \pi^I(X/k,x_2)$.
\end{theorem}

\begin{proof}

  Let $EtCov(X)$ be the category whose objects are pairs $(G^{const},P)$ where $G^{const}$ is a constant finite 
  group-scheme over $k$ and $P$ is a $G^{const}$-torsor over $X$. For each point $x_i$, we have functors 
  $F_i$ from $EtCov(X)$ to the category of sets, sending $(G^{const},P)$ to $P \times_X x_i$ for $i=1,2$.
  From \cite[Exp.~V, Corollaire 5.7]{SGA1-SMF} and \cite[Exp. V, \S 7]{SGA1-SMF}, 
  we have an isomorphism $\phi$ from $F_1$ to $F_2$. 
  We shall use the isomorphism $\phi$ to show that the categories $I(X/k,x_1)$ and $I(X/k,x_2)$ are equivalent.
  
  Let $(G,P,p_1)$ be a triple in $I(X/k,x_1)$. 
  Consider its \'etale quotient $(G^{et},P^{et},p_1^{et})$ where $G^{et}=G/G^0$, 
  $q:P\longrightarrow P^{et}:=P/G^0$ is the quotient and $p_1^{et}=q\circ p_1$. 
  Thus, $(G^{et},P^{et})$ is in $EtCov(X)$, and $p_1^{et} \in F_1(G^{et},P^{et})$.
  Let $p_2^{et}$ be the image of $p_1^{et}$ under the map 
  $$\phi(P^{et}):F_1(P^{et}) \longrightarrow F_2(P^{et}).$$ 
  Since the base field $k$ is perfect, we have that $P_{red}$ is isomorphic to $P^{et}$. 
  Let $p_2$ be the image of $p_2^{et}$ under the composition $P^{et} \xrightarrow \sim P_{red} \longrightarrow P$. 
  This induces a functor $\psi_{1,2}$ from $I(X/k,x_1)$ to $I(X/k,x_2)$ sending $(G,P,p_1)$ to $(G,P,p_2)$.
  Similarly, $\phi^{-1}$ gives us a functor $\psi_{2,1}$ from $I(X/k,x_2)$ to $I(X/k,x_1)$.
  We see that $\psi_{2,1}$ is a quasi-inverse of $\psi_{1,2}$.
  This gives us an equivalence of $I(X/k,x_1)$ and $I(X/k,x_2)$. 
  Thus, we have $\pi^I(X/k,x_1) \cong \pi^I(X/k,x_2)$.
\end{proof}

\begin{theorem}\label{fundamentalGroupIsGalois}
  Let $x:\spec(\bar k)\longrightarrow \spec(k)$ be a geometric point on $\spec(k)$. 
  Then the $k$-group scheme $\pi^I(\spec(k)/k,x)$ is the linearization of its \'etale fundamental group, i.e. $\pi^I(\spec(k)/k,x)$ is the group-scheme 
  associated to the absolute Galois group of $k$. 
  We shall abbreviate $\pi^I(\spec(k)/k,x)$ to just $\pi^I(k/k)$.
\end{theorem}

\begin{proof}
  Let $(G,P,p)$ be a triple in $I(\spec(k)/k,x)$. 
  Since $G^{red}$ is a closed subgroup-scheme of $G$, we have the morphism 
  $$f:(G^{red},P^{red},p) \longrightarrow (G,P,p)$$
  in $I(\spec(k)/k,x)$.
  Since $k$ is perfect, we have that $G^{red} \cong G^{et}$, and hence see that $G^{red}$ is a constant group-scheme. 
  Thus, we have that the full subcategory $J$ in $I(\spec(k)/k,x)$ consisting of triples $(H,Q,q)$, where $H$ is a constant 
  group-scheme, is cofinal inside $I(\spec(k)/k,x)$. 
  We get our result by taking the inverse limit over $J$.
\end{proof}

\begin{proposition}\label{relationOfIwithLandET}
  Let $X$ be a $k$-variety.
  Consider a geometric point  $x:\spec \bar k \longrightarrow X$ of $X$. 
  Denote by $\pi^{et}(X/k,x)$ the $k$-linearization of the \'etale fundamental group $\pi^{et}(X,x)$ of $X$.
  Then the following $k$-group-scheme homomorphisms 
  \begin{enumerate}
    \item $\pi^I(X/k,x) \longrightarrow \pi^{et}(X/k,x)$
    \item $\pi^I(X/k,x) \longrightarrow \pi^{L}(X/k,x)$
  \end{enumerate}
  are surjective.
\end{proposition}

\begin{proof}
  The linearization of the \'etale fundamental group is obtained by the full subcategory 
  $J$ of $N(X/k,x)$ whose objects are triple $(G,P,p)$, where $G$ is a constant finite group-scheme
  (\cite[Remark 4.6 (ii)]{zhangNorisFundamentalGroup2018}). 
   Now the result follows from \cite[Lemma 4.7]{zhangNorisFundamentalGroup2018}. 
\end{proof}

\begin{proposition}\label{forAlgClosISameAsN}
  Let $\bar k$ be an algebraically closed field. Let $X$ be a $\bar k$-variety with a rational point $x$.
  Let $\pi^N(X,x)$ denote Nori's fundamental group-scheme as defined in \cite{Nori1982}. 
  Then the group-schemes $\pi^I(X/\bar k,x)$ and $\pi^N(X,x)$ are isomorphic.
\end{proposition}

\begin{proof}
  Since $\bar k$ is algebraically closed, every finite \'etale group-scheme over $\bar k$ is constant. 
  Therefore, the category $I(X/\bar k,x)$ and the category $\mathcal C'$ in 
  \cite[Chapter II, Definition 1]{Nori1982} are the same.
\end{proof}

\begin{theorem}\label{smallerShortExactSequence}
  Let $X$ be a geometrically connected variety 
  over $k$ with a geometric point $\bar x:\spec \bar k \longrightarrow X$. 
  Let $l$ be a finite Galois extension of $k$ with Galois group $\Gamma$.
  Then we have that the sequence 
  $$ 0 \longrightarrow \pi^I(X_l/k,x) \longrightarrow \pi^I(X/k,x) \longrightarrow \Gamma \longrightarrow 0$$ is short exact.
\end{theorem}

\begin{proof}
  Consider the category $\mathcal C$, whose objects are triples $(G,P,p)$ in $I(X/k,x)$ equipped with a map 
  to $(\Gamma,X_l,x)$ with morphism $f:(G_1,P_1,p_1) \longrightarrow (G_2,P_2,p_2)$ defined as commuting triangles
  $$ 
  \begin{tikzcd}
    (G_1,P_1,p_1) \arrow[rd] \arrow[rr]& & (G_2,P_2,p_2)\arrow[ld] \\
    & (\Gamma,X_l,x).
  \end{tikzcd}
  $$
  Note that from the category $\mathcal C$ to the category of affine group-schemes over $k$, we have functors, 
  $F$ which sends a triple $(G,P,p)$ to $G$, 
  and $F'$ which sends a triple $(G,P,p)$ to the kernel of $G \longrightarrow \Gamma$.
  From the fact that $\lim F \longrightarrow \Gamma$ is surjective and that limits are left exact,
  we have that 
  $$ 0 \longrightarrow \lim F' \longrightarrow \lim F \longrightarrow \Gamma \longrightarrow 0$$
  is short exact.
  Since $I(X/k,x)$ is cofiltered, we have that $\lim F$ is $\pi^I(X/k,x)$.
  We shall identify $\lim F'$ with $\pi^I(X_l/k,x)$.

  We have a functor $\psi$ sending a triple $(G,P,p)$ in $\mathcal C$ to the triple $(G',P,p)$ in $I(X_l/k,x)$, 
  where $G'$ is the kernel of the map $G \longrightarrow \Gamma$.
  Denote by $U$ the functor which takes a triple $(G,P,p)$ in $I(X_l/k,x)$ and sends it to the affine group-scheme $G$.
  We see that $F' = U \circ \psi$.
  Now given a triple $(G,P,p)$ in $I(X_l/k,x)$, from Theorem \ref{towerOfTorsors} and 
  Theorem \ref{constantEtaleTowerOfTorsor} we have a triple $(\phi(\Gamma,G)\rtimes \Gamma,Z,z)$ in $I(X/k,x)$.
  The triple $(\phi(\Gamma,G)\rtimes \Gamma,Z,z)$ is equipped with the natural morphism to $(\Gamma,X_l,x)$, 
  giving us an object of $\mathcal C$, and 
  $\psi((\phi(\Gamma,G)\rtimes \Gamma,Z,z)) =(\phi(\Gamma,G),Z,z)$, which dominates the triple we 
  started with. 
  This gives us that $\lim F' = \lim U \circ \psi = \lim U$.
  Thus $\lim F'$ is the same as $\pi^I(X_l/k,x)$.
\end{proof}

\begin{theorem}\label{limitOfShortExactSequence}
  Let $X$ be a geometrically connected variety 
  over $k$ with a geometric point $\bar x:\spec \bar k \longrightarrow X$. 
  Then we have that the sequence 
  $$ 0 \longrightarrow \pi^I(X_{\bar k}/k,x) \longrightarrow \pi^I(X/k,x) \longrightarrow \pi^I(k/k) \longrightarrow 0$$ is short exact.
\end{theorem}

\begin{proof}
  Since taking cofiltered limits is left exact, we verify that the map $\pi^I(X/k,x) \longrightarrow \pi^I(k/k)$ 
  is surjective. This surjectivity is a consequence of Proposition \ref{relationOfIwithLandET} and Theorem \ref{fundamentalGroupIsGalois}.
\end{proof}

\begin{theorem}
  let $l$ be a finite Galois extension of $k$ inside $\bar k$ with Galois group $\Gamma$. 
  Let $X$ be a geometrically integral variety over $k$ with a geometric point $x:\spec \bar k \longrightarrow X$. 
  Then $\pi^I(X_l/l,x)$ is isomorphic to $\pi^I(X_l/k,x) \times l$.
\end{theorem}

\begin{proof}
  The map $\pi^I(X_l/l,x) \longrightarrow \pi^I(X_l/k,x) \times l$ is given by taking a triple $(G,P,p)$ 
  in $I(X_l/k,x)$ and sending it to $(G_l,P,p)$ in $I(X_l/l,x)$.
  We follow the proof of \cite{Nori1982}[Chapter II, Proposition 5].
  Using Theorem \ref{universalCover}, and Corollary \ref{unviersalPropertyOfFundamentalGroupScheme} 
  we get the universal torsors $U$ (and $V$ respectively) for group schemes $\pi^I(X_l/l,x)$ (and $\pi^I(X_l/k,x)$ respectively) over $X_l$ with a geometric point $u \in U$ 
  (and $v\in V$ respectively) lying over $x$.
  Since we have a map $V \longrightarrow X_l$, we observe that $V$ is also an $l$-scheme. 
  Note that $V$ is also a $\pi^I(X_l/k,x)\times_k l$-torsor over $X_l$ and hence $(\pi^I(X_l/k,x)\times_k l, V, v)$ is an object in $I(X_l/l,x)$.
  From the universal property of $\pi^I(X_l/l,x)$, we have a map
  \begin{equation}\label{map1}
  (\alpha,f):(\pi^I(X_l/l,x),U,u) \longrightarrow (\pi^I(X_l/k,x)\times_k l, V, v).
  \end{equation}

  For any $\sigma \in \Gamma$, from the universal property of 
  $\pi^I(X_l/l,x)$ 
  and $\pi^I(X_l/k,x)$ 
  we have a lift $A_\sigma$ 
  and $B_\sigma$ of $\sigma$, 
  such that the following diagram commutes:
  $$ 
  \begin{tikzcd}
    (\pi^I(X_l/l,x),U,u) \arrow[r,"A_\sigma"]\arrow[d] & (\pi^I(X_l/l,x),U,u) \arrow[d] \\
    (\pi^I(X_l/k,x)\times l,V,v) \arrow[r,"B_\sigma"]\arrow[d] & (\pi^I(X_l/k,x) \times l,V,v) \arrow[d] \\
    \spec l \arrow[r,"\sigma"] & \spec l.
  \end{tikzcd}
  $$
  For $\sigma, \tau$ in $\Gamma$, we see that $A_\sigma \circ A_\tau = A_{\sigma \tau}$
  and $B_\sigma \circ B_\tau = B_{\sigma \tau}$.

  This gives us Galois descent data $\{A_\sigma\}$ for the triple $(\pi^I(X_l/l,x),U,u)$.
  Thus $\pi^I(X_l/l,x)$ descends to a group-scheme $G$ over $k$, and $U$ descends to a scheme $U'$ over $k$,
  such that $U'$ is a $G$-torsor over $X$.
  This gives us a $G$-torsor $U' \times_k l \cong U$ over $X_l$ and hence a triple $(G,U,u)$ in the category $I(X_l/k,x)$.
  The universality of $V$ gives a map $(\pi^I(X_l/k,x),V,v)\longrightarrow (G,U,u)$, which induces a map 
  $(\pi^I(X_l/k,x)_l,V,v)\longrightarrow (G_l,U,u)$. 
  Since $G_l$ is $\pi^I(X_l/l,x)$, we get a map
  \begin{equation}\label{map2}
   (\pi^I(X_l/k,x)_l,V,v)\longrightarrow (\pi^I(X_l/l,x),U,u).
  \end{equation}
  From the universal property of $\pi^I(X_l/l,x)$, we get that the composition obtained from \eqref{map1} and \eqref{map2}
  $$ 
  \pi^I(X_l/l,x) \longrightarrow \pi^I(X_l/k,x) \times l \longrightarrow \pi^I(X_l/l,x)
  $$
  is the identity morphism on $\pi^I(X_l/l,x)$.

  Similarly, the descent data $\{B_\sigma \}$ of $(\pi^I(X_l/k,x)\times l,V,v)$ gives us a $\pi^I(X_l/k,x)$-torsor 
  $V'$ over $X$. 
  From the diagram, we have that $(\alpha,f) \circ A_\sigma = B_\sigma \circ (\alpha,f)$.
  Thus we have a group-scheme homomorphism $G \longrightarrow \pi^I(X_l/k,x)$ and a
  map $U' \longrightarrow V'$ which intertwines the action of $G$ and $\pi^I(X_l/k,x)$.
  Via base change $X_l \longrightarrow X$, we have $(G,U,u) \longrightarrow (\pi^I(X_l/k,x),V,v)$.
  From the universal property of $\pi^I(X_l/k,x)$, we have that the composition
  $$\pi^I(X_l/k,x) \longrightarrow G \longrightarrow \pi^I(X_l/k,x)$$
  is the identity map.
  This gives us the required result.
\end{proof}

\begin{cor}\label{NoriFundamentalGroupSchemeIsTheKernel}
  Let $X$ be a geometrically connected variety over $k$ with a geometric point $x:\spec \bar k \longrightarrow X$. 
  Then $\pi^I(X_{\bar k}/{\bar k},x)$ is isomorphic to $\pi^I(X_{\bar k}/k,x) \times {\bar k}$.
\end{cor}

\begin{theorem}\label{shortexactsequence}
  Let $X$ be a geometrically connected variety over $k$ with a geometric point $\bar x$. 
  Then we have that the sequence
  $$0 \longrightarrow \pi^N(X_{\bar k},\bar x) \longrightarrow \pi^I(X/k,\bar x)\times \bar k \longrightarrow 
  \pi^I(k/k)\times \bar k \longrightarrow 0 $$
  is exact.
\end{theorem}

\begin{proof}
  Combining Theorem \ref{forAlgClosISameAsN},
  Theorem \ref{limitOfShortExactSequence} and Corollary \ref{NoriFundamentalGroupSchemeIsTheKernel},
  we get the desired result.
\end{proof}

\section{Tame Fundamental group}

\subsection{Defintion and Properties}
We recall the following definitions of tameness from 
\cite{kerz2008tameness}.

\begin{definition}[curve-tame]
  Let $f:Y \longrightarrow X$ be an \'etale covering of $k$-varieties. 
  We say that $f$ is curve-tame if for all non-constant morphisms
  $j:C \longrightarrow X$, where $C$ is a regular curve over $k$, the base change $Y\times_X C \longrightarrow C$ is at most
  tamely ramified at points $x\in \bar C\setminus C$ where $\bar C$ is the regular projective completion of $C$.
\end{definition}

\begin{convention}\label{curveTameAlongDiv}
  Let $X$ be a smooth projective variety over a field $k$ and let $D$ be a divisor on $X$. 
  Let $f:Y \longrightarrow X$ be a morphism of $k$-varieties. We say that $f$ is curve-tame if 
  the restriction $f'$ of $f$ from $Y \setminus f^{-1}(D)$ to $X \setminus D$ is an \'etale covering 
  which is curve-tame.
\end{convention}

\begin{definition}[numerically tame]
  Let $k$ be a field of characteristic $p$.
  Let $X$ be a normal $k$-variety, with a fixed compactification $\tilde X$,
  and suppose that $\tilde X$ is normal and connected.
  Let $f:Y \longrightarrow X$ be an \'etale morphism of $k$-varieties.
  Suppose that $f$ is a $\Gamma$-Galois cover. 
  Let $\tilde f: \tilde Y \longrightarrow \tilde X$ 
  be the normalisation of $\tilde X$ in the function field $k(Y)$ of $Y$. 
  We say that $f$ (or $\tilde f$) is numerically tamely ramified over $\tilde X \setminus X$ if, for all 
  $y \in \tilde Y \setminus Y$, the inertia group $I_y$ has order prime to $p$.
\end{definition}



For the rest of the section, let $X$ be a smooth projective variety over a perfect field $k$ with a fixed algebraic closure $\bar k$. 
  Let $D$ be a divisor on $X$. 
  Let $x:\spec \bar k \longrightarrow X$ be a geometric point outside $D$.

\begin{definition}
  We define the category $\mathcal C^{nt}(X/k,D,x)$ as the full subcategory of $I(X\setminus D/k,x)$ consisting of 
  objects $(G,P,p)$ such that there is a $f:Y \longrightarrow X$ which is numerically tamely ramified along $D$, satisfying
  the property that the $G$-torsor $P \times_{(X \setminus D)} (Y \setminus f^{-1}(D))$ on 
  $Y \setminus f^{-1}(D)$ extends
  to a $G$-torsor $Q$ on $Y$, i.e. $Q \times_Y (Y \setminus f^{-1}(D))$ is isomorphic to 
  $P \times _{(X \setminus D)} (Y\setminus f^{-1}(D))$ as $G$-torsors.
\end{definition}

\begin{proposition}\label{categoryNTAdmitsFiberProducts}
  The category $\mathcal C^{nt}(X/k,D,x)$ admits fiber products.
\end{proposition}
\begin{proof} 
  Let $f_i:Y_i \longrightarrow X$ and $h:Z\longrightarrow X$ be numerically tame, Galois cover which is \'etale on the complement of $D$ for $i=1,2$. 
  Let $Y$ be a connected dominating component of the normalisation of the fiber 
  product $Y_1\times_X Y_2\times_X Z$ and $f:Y\longrightarrow X$ be the finite cover.
  Let $g_i:Y\longrightarrow Y_i$ and $g:Y\longrightarrow Z$ be the finite covers obtained from the three projections maps. 
  Note that $f$, $g_1$, $g_2$ and $g$ are Galois numerically tame covers, \'etale above the complement of $D$. Let $X^0=X\setminus D$, $Y_i^0=Y_i\setminus f_i^{-1}(D)$ and $Z^0=Z\setminus h^{-1}(D)$. 
  
  We conclude the proof by considering a diagram 
  $$ 
  \begin{tikzcd}
  (G_1,P_1,p_1) \arrow[rd] & & (G_2,P_2,p_2) \arrow[ld] \\
  &(H,Q,q)
  \end{tikzcd}
  $$
  in $\mathcal C^{nt}(X/k,D,x)$ and showing that there is 
  a triple $(G,P,p)$ lying over both of them. Suppose $f_i:Y_i \longrightarrow X$ are Galois covers numerically-tamely ramified at most over 
  $D$ and that the $G_i$-torsor $P_i\times_{X^0} Y_i^0$ extends to a $G_i$-torsor $P_i'$ on $Y_i$. 
  Similarly we have a cover $h:Z \longrightarrow X$ such the $H$-torsor $Q\times_{X^0}Z^0$ extends to the $H$-torsor $Q'$ over $Z$.
  Then from the above construction, we have a Galois numerically tame cover $Y\longrightarrow X$, and maps $g: Y \longrightarrow Z$ and
  $g_i:Y \longrightarrow Y_i$, giving us $H$-torsor $Q'\times_Z Y$ and $G_i$-torsor $P_i' \times_{Y_i} Y$ on $Y$. Note that we can choose the dominating component of $Y$ containing the point $p=(p_1,p_2,q)$ in the above construction as $f_1, f_2$ and $h$ are \'etale at $p_1, p_2$ and $q$ respectively. Let $Y^0=Y\setminus f^{-1}(D)$.
  We observe that the fiber product $(G_1 \times_H G_2, (P_1 \times_Q P_2)\times_{X^0}Y^0, p)$ is a torsor over   
  $Y^0$ which is a restriction of the $G_1 \times_H G_2$-torsor $(P_1' \times_{Y_1} Y) \times_ Y (P_2' \times _{Y_2} Y)$ over $Y$ to $Y^0$.
  So the fiber products exists in $\mathcal C^{nt}(X/k,D,x)$.
\end{proof}

\begin{proposition}\label{categoryNTISCoFiltered}
  The category $\mathcal C^{nt}(X/k,D,x)$ is cofiltered.
\end{proposition}

\begin{proof}
  From Theorem \ref{categoryNTAdmitsFiberProducts}, we have that the category admits fiber product. 
  The object $(\spec k, X, x)$ is the final object of the category.
  From \cite[\href{https://stacks.math.columbia.edu/tag/002O}{Lemma 002O}]{stacks-project}, 
  we conclude that the category is cofiltered.
\end{proof}

\begin{definition}
  We have a functor $F$ from $\mathcal C^{nt}(X/k,D,x)$ to the category of finite group-schemes,
  sending the triple $(G,P,p)$ to $G$. 
  Since the category $\mathcal C^{nt}(X/k,D,x)$ is cofiltered, the limit of $F$ exists, 
  which we shall call $\pi^{nt}(X/k,D,x)$.
\end{definition}

\begin{definition}
  We similarly define $\mathcal C^{ct}(X/k,D,x)$ as the 
  full subcategory of $I(X\setminus D/k,x)$ consisting of triples $(G,P,p)$ for which there exists a morphism
  $f:Y \longrightarrow X$ that is curve-tame along $D$, satisfying the property that the $G$-torsor 
  $P \times _{(X \setminus D)} (Y \setminus f^{-1}(D))$ on $Y \setminus f^{-1}(D)$ extends to a $G$-torsor $Q$ on 
  $Y$, i.e., the restriction $Q \times _Y ( Y \setminus f^{-1}(D))$ is isomorphic to 
  $P \times _{(X \setminus D)} (Y\setminus f^{-1}(D))$.
\end{definition}

\begin{theorem}
  The category $\mathcal C^{ct}(X/k,D,x)$ is cofiltered.
\end{theorem}

\begin{proof}
  Same as Theorem \ref{categoryNTISCoFiltered}.
\end{proof}

\begin{definition}
  We have a functor $F$ from $\mathcal C^{ct}(X/k,D,x)$ to the category of finite group-schemes, sending 
  the triple $(G,P,p)$ to $G$. 
  Since the category $\mathcal C^{ct}(X/k,D,x)$ is cofiltered, 
  we have that the limit of $F$ exists, which we shall call $\pi^{ct}(X/k,D,x)$.
\end{definition}

\begin{theorem}\label{nttoctepi}
	Let $X$ be a smooth projective variety over $k$ and let $D \subset X$ be a reduced divisor on $X$.  
  Then there is an epimorphism $\pi^{ct}(X/k,D,x) \longrightarrow \pi^{nt}(X/k,D,x).$
\end{theorem}

\begin{proof}
  From \cite[Theorem 5.3]{kerz2008tameness}, we know that if $f:Y\longrightarrow X$ is numerically tame, 
  then $f$ is also curve-tame. 
  This gives us a functor $\mathcal C^{nt}(X/k,D,x) \longrightarrow \mathcal C^{ct}(X/k,D,x)$. 
  This induces the required map upon taking limits. 
  We see that the map is surjective by \cite[Lemma 4.7]{zhangNorisFundamentalGroup2018}.
\end{proof}

\begin{remark} \label{nttoctiso} 
When $D$ is a simple normal crossing divisor, then the above epimorphism is an isomorphism. 
\end{remark}

\begin{remark}
 Theorem \ref{nttoctepi} and Remark \ref{nttoctiso} follow from Proposition 3.1 and the remark following it in
\cite{BISWAS2025315}.
\end{remark}
 
\begin{theorem}\label{Itoctepi}
  Let $k$ be a perfect field with algebraic closure $\bar k$, and let $X$ be a smooth projective variety over $k$. 
  Let $D$ be a divisor on $X$, and let $x:\spec \bar k \longrightarrow X$ be a geometric point of $X$ outside $D$.
  Then $\pi^I(X\setminus D/k,x) \longrightarrow \pi^{ct}(X/k,D,x)$ is a surjection.
\end{theorem}

\begin{proof}
  We have the functor $F$, given by the inclusion, which sends an object $(G,P,p)$ of $\mathcal C^{ct}(X/k,D,x)$
  to the object $(G,P,p)$ in $I(X\setminus D/k,x)$. 

  Let $(G,P,p)$ be an object in $\mathcal C^{ct}(X/k,D,x)$. Suppose we have $(H,Q,q)$ a subobject of 
  $(G,P,p)$ in $I(X\setminus D/k,x)$, which means that the group-scheme homomorphism is a closed immersion.
  We shall show that $(H,Q,q)$ lies in $\mathcal C^{ct}(X/k,D,x)$. 
  Suppose that we have a $f:Y \longrightarrow X$ such that $(G,P,p)$ extends to a $G$-torsor $P'$ over $Y$. 
  Then the subobject $(H,Q,q)$ also extends to a $H$-torsor $Q'$ along $Y$. 
  Thus, $(H,Q,q)$ is in $\mathcal C^{ct}(X/k,D,x)$.
  By \cite[Lemma 4.7]{zhangNorisFundamentalGroup2018}, we have that the morphism
  $$\pi^I(X\setminus D/k,x) \longrightarrow \pi^{ct}(X/k,D,x)$$ is a surjection.
\end{proof}

\begin{remark}
 Note that when $D$ is empty then $\pi^{nt}(X/k,D,x)=\pi^I(X/k,x)$ as every object in $I(X/k,x)$ is also an object of $\mathcal C^{nt}(X/k,D,x)$.
\end{remark}

We now extend Theorem \ref{shortexactsequence} to the case of tame fundamental group-schemes. 

\begin{theorem}\label{tameshortexactsequence}
  Let $X$ be a geometrically connected smooth projective variety over a perfect field $k$.
  Let $D$ be a reduced divisor on $X$.
  Let $x:\spec \bar k \longrightarrow X$ be a geometric point with its image lying outside $D$.
  Then the sequence 
  $$ 
  0 \longrightarrow \pi^{nt}(X_{\bar k}/\bar k,D_{\bar k},x) \longrightarrow 
  \pi^{nt}(X/k,D,x)\times \bar k \longrightarrow \pi^{nt}(k/k) \times \bar k\longrightarrow 0
  $$
  is exact.
\end{theorem}

\begin{proof}
 The argument here is essentially the same as the proof of Theorem \ref{shortexactsequence}. 
\end{proof}

\begin{remark}
 The same statement holds for the curve-tame fundamental group. 
\end{remark}

\subsection{Comparision with another Tame Fundamental Group Scheme}

We now show that when $k$ is an algebraically closed field, 
the tame Fundamental group-scheme defined above is same the tame fundamental group-scheme 
defined in \cite{BISWAS2025315}.
  Let $X$ be a smooth projective variety over $k$ and $D$ be a divisor on $X$. 
  Let $x: \spec k \longrightarrow X$ be a geometric point of $X$.
We recall the definition of $Vect^{f,nt}(X,D)$ as stated in \cite{BISWAS2025315}.
\begin{definition}\label{numTameTanakian}
  Let $$Vect^{f,nt}(X,D)$$ be the category defined as follows: 
  \begin{enumerate}
    \item 
      The objects are pairs $(f:Y \longrightarrow X,E)$, where $f$ is a numerically tamely ramified Galois cover \'etale 
      outside $D$, and $E$ is a $\aut(Y/X)$-equivariant essentially finite vector bundle on $Y$.
    \item 
      Let $\mathcal E_i = (f_i:Y_i \longrightarrow X, E_i)$ for $i=1,2$ be two objects and let 
      $f:Y \longrightarrow X$ be a tamely ramified Galois cover of $X$ which is \'etale outside $D$ while dominating 
      both $f_1$ and $f_2$. Let $g_i: Y \longrightarrow Y_i$ be such that $f_i \circ g_i = f$. Then 
      $g_i^*E_i$ are $\aut(Y/X)$-equivariant bundles on $Y$.
    \item 
      Denote by $\Hom (\mathcal E_1, \mathcal E_2)$ by the set of $\aut(Y/X)$-equivariant homomorphisms from 
      $g_1^*E_1$ to $g_2^*E_2$. 
    \item 
      The tensor product is defined as 
      $$\mathcal E_1 \otimes \mathcal E_2 = (f:Y \longrightarrow X, g_1^*E_1 \otimes g_2^*E_2)$$
      and duals are defined as 
      $$\mathcal E_1 ^* = (f_1,E_1 ^*)$$
  \end{enumerate}
\end{definition}

  By \cite[Proposition 2.10]{BISWAS2025315}, the category $Vect^{f,nt}(X,D)$ in Definition \ref{numTameTanakian} is Tannakian. For a closed $x\in X\setminus D$, there is fiber functor to the category of vector spaces over $k$. 
  We denote its Tannaka dual by $\tilde \pi ^ {nt}(X,D,x)$.

\begin{remark} 
  One may similarly define $\tilde \pi^{ct}(X,D,x)$.
\end{remark}

\begin{proposition}\label{morphismInducesTorsor}
  Suppose we have a finite group-scheme $G$ and a map 
  $$\phi:\tilde \pi^{nt}(X,D,x) \longrightarrow G.$$ 
  Then we have a morphism $f: Y \longrightarrow X$, which is a tamely ramified Galois cover \'etale outside $D$ and a 
  $G$-torsor $P$ on $X \setminus D$, such that there is a $G$-torsor $P'$ on $Y$ satisfying that
  $P' \times_Y (Y \setminus f^{-1}(D))$ is isomorphic as a $G$-torsor to 
  $P \times_{(X \setminus D)} (Y \setminus f^{-1}(D))$.
\end{proposition}

\begin{proof}
  We have that $\phi$ induces a functor $\bar \phi$ from $G-mod$ to $Vect^{f,nt}(X,D)$.
  Since $G$ is a finite group-scheme over $k$, we have from \cite[Proposition 6.1]{milneTannakian2025} that 
  the category of representations of $G$ is generated by a single representation $T$. 
  Let $(f:Y \longrightarrow X,E)$ be the image of $T$ under $\bar \phi$. Let $EV(f)$ denote the category 
  of $\aut (Y/X)$-equivariant essentially finite vector bundles on $Y$. So we have that 
  the functor $\bar \phi$ factors via the inclusion $EV(f) \longrightarrow Vect^{f,nt}(X,D)$.
  So we have a functor from $G-mod$ to $EV(f)$.
  From \cite[Theorem 2.2.]{Biswas2018Tannakian} we have a $\aut(Y/X)$-equivariant $G$-torsor $P'$ over $Y$. 
  Since $f$ is Galois \'etale outside $D$, we have via Galois \'etale descent, a $G$-torsor $P$ over $X \setminus D$.
\end{proof}

\begin{proposition}\label{torsorGivesMorphism}
  Suppose there is a Galois cover $f:Y \longrightarrow X$, tamely ramified, \'etale outside $D$ and a 
  $G$-torsor $P$ on $X \setminus D$, which extends to a $\aut(Y/X)$-equivariant $G$-torsor $P'$ on $Y$. 
  Then we have a group-scheme homomorphism
  $$\tilde \pi^{nt}(X,D,x) \longrightarrow G.$$ 
\end{proposition}

\begin{proof}
  From \cite[Theorem 2.2.]{Biswas2018Tannakian}, we have that a $\aut(Y/X)$-equivariant $G$-torsor corresponds to 
  a functor $F$ from $G-mod$ to the category of $\aut(Y/X)$-equivariant vector bundles. 
  From \cite[Chapter 1, Proposition 3.8]{Nori1982}, we have that for any object $T$ in $G-mod$, 
  the underlying vector bundle of $F(V)$ is essentially finite. 
  So we have that $F$ gives us a functor 
  from $G-mod$ to the category of $\aut(Y/X)$-equivariant essentially finite vector bundles on $Y$. 
  We have a natural inclusion functor $j$ from the category of $\aut(Y/X)$-equivariant essentially finite 
  vector bundles on $Y$ to the category $Vect^{f,nt}(X,D)$ which sends $E$ to $(f,E)$.
  Composing $F$ with the inclusion $j$, we get a functor from $G-mod$ to $Vect^{f,nt}(X,D)$. 
  This functor induces the map 
  $$\tilde \pi^{nt}(X/D,x) \longrightarrow G.$$ 
\end{proof}

\begin{theorem}\label{vectNTcatAndNTorsorsAreEquivalent}
  The category of finite $k$-group-schemes $G$ equipped with a $k$-group-scheme homomorphism 
  $$\tilde \pi^{nt}(X,D,x) \longrightarrow G,$$ 
  where morphisms from $\tilde \pi^{nt}(X,D,x) \longrightarrow G$ to $\tilde \pi^{nt}(X,D,x) \longrightarrow H$ 
  are commutative triangles 
  $$ 
  \begin{tikzcd}
    & \tilde \pi^{nt}(X/D,x) \arrow[ld]\arrow[rd] & \\
    G \arrow[rr] &&H
  \end{tikzcd}
  $$
  is equivalent to the category of triples $\mathcal C^{nt}(X/k,D,x)$.
\end{theorem}

\begin{proof}
  Denote by $\Hom_{grp.sch}(\tilde \pi^{nt}(X/k,x),-)$ the category in the hypothesis whose objects are 
  finite $k$-group-schemes $G$ equipped with a morphism $\tilde \pi^{nt}(X/D,x) \longrightarrow G$.

  Proposition \ref{morphismInducesTorsor} gives a functor $F$ from $\Hom_{grp.sch}(\tilde \pi^{nt}(X/k,x),-)$ to
  $\mathcal C ^{nt}(X/k,D,x)$. 
  From Proposition \ref{torsorGivesMorphism}, we have a functor $G$ from 
  $\mathcal C ^{nt}(X/k,D,x)$ 
  to 
  $\Hom_{grp.sch}(\tilde \pi^{nt}(X/k,x),-)$
  From \cite[Theorem 2.2]{Biswas2018Tannakian}, we have that $F$ and $G$ are quasi-inverses of each other.
  So the categories are equivalent.
\end{proof}

\begin{cor}\label{NTandUsualFundamentalGroupsAreSame}
  We have that $\pi^{nt}(X/k,D,x) \cong \tilde \pi^{nt}(X,D,x)$.
\end{cor}

\begin{proof}
  From Theorem \ref{vectNTcatAndNTorsorsAreEquivalent}, we have a map 
  $$\phi:\tilde \pi^{nt}(X,D,x) \longrightarrow \pi^{nt}(X/k,D,x).$$
  We see that $\tilde \pi^{nt}(X,D,x)$ is profinite as $Vect^{f,nt}(X,D)$ is the colimit of 
  Tannakian subcategories generated by finitely many objects $(f_i:Y_i \longrightarrow X, E_i)$ 
  where the underlying vector bundle $E_i$ is essentially finite. 
  Since $\tilde \pi^{nt}(X,D,x)$ is profinite, we 
  have a map 
  $$\psi:\pi^{nt}(X/k,D,x) \longrightarrow \tilde \pi^{nt}(X,D,x).$$
  We have that the category $\mathcal D$ and the category $\Hom(\pi^{nt}(X/k,D,x), - )$ as defined in 
  Corollary \ref{unviersalPropertyOfFundamentalGroupScheme} are equivalent.
  Since both are profinite group-scheme we conclude that $\phi$ and $\psi$ are inverses of each other by Yoneda lemma.
\end{proof}

\section{Lefschetz Type Theorem}
In this section, we extend the below Lefschetz type theorem to the fundamental group-scheme $\pi^I(X/k,x)$.
\begin{theorem}[\cite{BiswasHolla2007}, Theorem 1.1]
  Let $X$ be a smooth projective variety defined over an algebraically closed
  field and let $L$ be an ample line bundle over $X$.
  \begin{enumerate}
    \item 
      Assume that $\dim X \geq 2$. 
      There is an integer $d_1(X, L)$ such that for any smooth divisor $D \in |L^{\otimes d}|$, 
      where $d > d_1(X, L)$, the natural homomorphism between fundamental group-schemes
      $$\rho : \pi^N(D, x_0) \longrightarrow \pi^N(X, x_0)$$
      is surjective (faithfully flat), where $x_0$ is any $k$–rational point of $D$.
  \item 
      Assume that $\dim X \geq 3$. There is an integer $d_2(X, L)$ such that for any smooth
      divisor $D \in |L^{\otimes d}|$, where $d > d_2(X, L)$, the homomorphism $\rho$, as defined above,
      is a closed immersion. 
      So combining with statement (1), it follows that $\rho$ is an isomorphism.
  \end{enumerate}
\end{theorem}

From this theorem, we conclude:
\begin{theorem}\label{LefschetzExtended}
  Let $X$ be a geometrically connected smooth 
  projective variety over a perfect field $k$, and $L$ be an ample line 
  bundle over $X$. 
  Let $\bar k$ be a fixed algebraic closure of $k$.
  \begin{enumerate}
    \item 
      Assume that $\dim X \geq 2$. Then there is an integer $d_1(X,L)$ such that for any smooth divisor 
      $D \in |L^{\otimes d}|$, where $d > d_1(X,L)$, the natural homomorphism between the fundamental group-schemes
      $$\rho: \pi^I(D/k,x) \longrightarrow \pi^I(X/k,x)$$
      is surjective (faithfully flat), where $x$ is a geometric point of $D$. 
    \item 
      Assume that $\dim X\geq 3$. There is an integer $d_2(X,L)$ such that for any smooth divisor
      $D \in |L^ {\otimes d}|$ where $d > d_2(X,L)$, the homomorphism $\rho$ is an isomorphism.
  \end{enumerate}
\end{theorem}

\begin{proof}
  Let $D \in |L ^{\otimes d}|$ be a smooth divisor and let $\bar x:\spec \bar k \longrightarrow D$ be a geometric point of
  $D$. From 
  the short exact sequence (Theorem \ref{shortexactsequence}), we have the diagram 
  $$\begin{tikzcd}
    0\arrow [r] & \pi^N(D_{\bar k},\bar x)\arrow [r]\arrow[d,"\phi"] & \pi^I(D/k,\bar x)\times\bar k
    \arrow [r]\arrow[d,"\rho_{\bar k}"]&\pi^I(k/k,\bar x)\times \bar k\arrow [r]\arrow[d]& 0 \\
    0\arrow [r] & \pi^N(X_{\bar k},\bar x)\arrow [r] & \pi^I(X/k,\bar x)\times \bar k\arrow [r] &  
    \pi^I(k/k,\bar x) \times \bar k\arrow [r] & 0 
  \end{tikzcd}$$ 
  where the rows are short exact and the vertical map on the right side is the identity morphism. 
  Now there is an 
  integer $d_1(X_{\bar k},L_{\bar k})$ such that for $d> d_1(X_{\bar k},L_{\bar k})$, the map $\phi$ is a surjection by above result over $\bar k$.
  From Lemma \ref{fiveLemma}, the map $\rho_{\bar k}$ is a surjection.

  Similarly when $\dim(X)\ge 3$, there is an integer $d_2(X_{\bar k}, L_{\bar k})$ such that for $d > d_2(X_{\bar k}, L_{\bar k})$, 
  the map $\phi$ is an isomorphism. 
  Hence $\rho_{\bar k}$ is also an isomorphism as it is a morphism of $\pi^N(X_{\bar k},\bar x)$-torsors over the same base.
\end{proof}

Next we look at tame fundamental group-schemes. 

\begin{theorem}\label{tameLefschetz}
  Let $X$ be a geometrically smooth projective variety over a perfect field $k$. Let $D$ be a 
  strict normal crossing divisor on $X$ and let 
  $x:\spec \bar k \longrightarrow X$ be a geometric point of $X$, whose image lies outside $D$. We fix a very 
  ample line bundle $\mathcal O(1)$ on $X$. Suppose $Z$ is a reduced smooth hypersurface on $X$ of degree $d$.
  Then we have an epimorphism $$\pi^{nt}(Z/k,Z\cap D,x)\longrightarrow\pi^{nt}(X/k,D,x)$$ for large $d$.
\end{theorem}

\begin{proof}
  In view of Corollary \ref{NTandUsualFundamentalGroupsAreSame}, using Theorem 4.5 and Theorem 3.2 from \cite{BISWAS2025315}, 
   we have that 
  $$\pi^{nt}(Z_{\bar k}/\bar k,Z_{\bar k}\cap D_{\bar k},x) \longrightarrow 
  \pi^{nt}(X_{\bar k}/\bar k,D_{\bar k},x)$$
  is an epimorphism. Rest of the argument is same as in the previous result.
\end{proof}

\bibliographystyle{plain}
\bibliography{references.bib}

\end{document}